\documentclass[11pt]{amsart}
\usepackage{amsmath,amssymb,amsthm}
\usepackage[margin=1.1in]{geometry}
\usepackage{url}
\newtheorem{theorem}{Theorem}[section]
\newtheorem{corollary}[theorem]{Corollary}
\newtheorem{proposition}[theorem]{Proposition}
\theoremstyle{definition}
\newtheorem{example}[theorem]{Example}
\DeclareMathOperator{\Mat}{Mat}
\DeclareMathOperator{\tr}{tr}
\DeclareMathOperator{\Frac}{Frac}
\DeclareMathOperator{\diag}{diag}
\newcommand{\m}{\mathfrak m}
\title[Graded obstructions and spectral splitting]{Graded obstructions to multiplicative roots of formal power series and applications to spectral splitting}
\author{Motaz Mokatren}
\address{Department of Electrical and Electronics Engineering, Kinneret College, Israel}
\email{motaz\_mok@mx.kinneret.ac.il}
\begin{document}
\begin{abstract}
We study the image of the power map on a complete regular local ring over a field of characteristic zero. After fixing a nonzero homogeneous initial root, we identify the successive obstructions with graded components of a single hypersurface algebra. We describe the finite jet image as a polynomial graph, compute its codimension, and obtain explicit equations and certificates for failure of root extraction. A family with arbitrarily delayed obstructions shows that no uniform truncation bound exists. For polynomial input we nevertheless obtain a finite decision criterion by unique factorization. Applications include splitting and diagonalization of quadratic spectral families, normal forms for cyclic covers, and an exact criterion for the determinant of a homogeneous perturbation of a scalar matrix to be a perfect power.
\end{abstract}
\maketitle
\section{Introduction}
The extraction of multiplicative roots in power series rings has been studied by Brown \cite{brown1965,brown1967}, and in algorithmic form by Bugajewski and Gan \cite{bugajewski2021}. In several variables, Ma\'ckowiak and Mokatren \cite{mackowiak2025} derive successive coefficient systems for roots of nonunits. Unlike the one-variable situation, the existence of a root of the initial homogeneous form does not imply the existence of a root of the entire series. The purpose of this paper is to identify the algebraic object that governs this failure and to use it to describe the image of the power map at every finite order.

The essential observation is that the linear operator at every lifting step is multiplication by the same polynomial, namely the derivative of the power map evaluated at the initial root. Its cokernel is therefore a graded component of a hypersurface ring. This gives a uniform description of all obstruction spaces, including their dimensions, and shows that the apparent freedom in the successive linear systems of \cite{mackowiak2025} disappears once the initial root is fixed. We then pass from individual coefficient systems to equations defining entire families of jets. The resulting description is useful for formal spectral problems, where a discriminant may have a square initial form without admitting a square root.

Throughout, $K$ is a field of characteristic zero, $S=K[x_1,\ldots,x_q]$, $R=K[[x_1,\ldots,x_q]]$, and $\m=(x_1,\ldots,x_q)$. Write $S_d$ for the homogeneous component of degree $d$, with $S_d=0$ for $d<0$. We use $r(d)=\binom{d+q-1}{q-1}$ for $d\geq0$ and $r(d)=0$ otherwise. The order of a nonzero series is its least nonzero homogeneous degree. All infinite sums below are interpreted in the $\m$-adic topology. We fix $n\geq2$.

\section{The graded lifting theorem}
Let $h\in S_m$ be nonzero, with $m\geq1$, and set $a=(n-1)m$. Consider
\[
 f=h^n+\sum_{j\geq1} f_{nm+j},\qquad f_d\in S_d.
\]
The root, if it exists with initial form $h$, must have the shape $g=h+\sum_{j\geq1}u_j$, where $u_j\in S_{m+j}$.

\begin{theorem}\label{thm:lifting}
Suppose $u_1,\ldots,u_{j-1}$ have been constructed so that $g_{<j}=h+\sum_{i<j}u_i$ satisfies $f-g_{<j}^n\in\m^{nm+j}$. Define
\[
 b_j=[f-g_{<j}^n]_{nm+j},\qquad o_j=[b_j]\in(S/(h^{n-1}))_{nm+j}.
\]
A lift through degree $nm+j$ exists if and only if $o_j=0$. In that case it is unique and is given by $u_j=b_j/(nh^{n-1})$. A formal root with initial form $h$ exists precisely when this recursive procedure never fails.
\end{theorem}
\begin{proof}
For $u\in S_{m+j}$ the binomial expansion gives
\[
 (g_{<j}+u)^n\equiv g_{<j}^n+nh^{n-1}u\pmod{\m^{nm+j+1}}.
\]
Indeed, a term involving two copies of $u$ has degree at least $nm+2j$, and replacing any factor $h$ in the linear term by a higher homogeneous component increases its degree. Thus the lifting equation is $nh^{n-1}u=b_j$. Since $S$ is a domain and $n$ is invertible, multiplication by $nh^{n-1}$ is injective. Its image in the required degree is precisely the degree $nm+j$ part of the principal ideal $(h^{n-1})$. This proves the finite assertion. If every lift exists, completeness gives a series $g$ with $f-g^n$ in every power of $\m$, hence equal to zero. Conversely, the homogeneous components of any root must solve these equations.
\end{proof}

\begin{corollary}\label{cor:dimensions}
The obstruction space at step $j$ has dimension
\[
 c_j=r(nm+j)-r(m+j).
\]
Its dimensions are independent of the factorization of $h$. The Hilbert series of the full obstruction algebra is $(1-t^a)/(1-t)^q$.
\end{corollary}
\begin{proof}
Use the graded exact sequence $0\to S(-a)\xrightarrow{h^{n-1}}S\to S/(h^{n-1})\to0$ and take homogeneous components.
\end{proof}

For $q=2$ this yields exactly $(n-1)m$ independent linear obstruction coordinates at each step. For $q=3$ it yields $a(m+j+1)+a(a+1)/2$. For $q=1$ the obstruction spaces vanish in the degrees in question, recovering the familiar one-variable criterion. The unit case is likewise unobstructed once a constant root is chosen, since $h^{n-1}$ is invertible.

If $h$ and $h'$ are two initial roots of the same homogeneous form, their quotient in the fraction field satisfies $(h'/h)^n=1$. Since a rational function algebraic over $K$ belongs to $K$, $h'=\zeta h$ for some $\zeta\in K$ with $\zeta^n=1$. Thus failure for one initial root implies failure for all: multiplication by $\zeta$ transports every successful lift. The same argument in the fraction field of $R$, or the first differing homogeneous component, proves uniqueness up to these scalars for full roots.

\section{The geometry of finite jet images}
Fix $N\geq1$ and define affine spaces $U_N=\bigoplus_{j=1}^N S_{m+j}$ and $V_N=\bigoplus_{j=1}^N S_{nm+j}$. The map $P_N:U_N\to V_N$ sends $(u_j)$ to the corresponding homogeneous components of $(h+\sum u_j)^n$.

\begin{theorem}\label{thm:jet}
The map $P_N$ is a closed immersion of affine schemes. Its image is a polynomial graph, isomorphic to $U_N$, and is a smooth complete intersection of codimension
\[
 C_N=\binom{nm+N+q}{q}-\binom{nm+q}{q}-\binom{m+N+q}{q}+\binom{m+q}{q}.
\]
In particular, its defining ideal admits $C_N$ polynomial generators forming a regular sequence.
\end{theorem}
\begin{proof}
For each $j$ choose a complement $W_j$ to $nh^{n-1}S_{m+j}$ in $S_{nm+j}$. Let $L_j$ be the inverse of multiplication by $nh^{n-1}$ on its image, extended by zero on $W_j$, and let $Q_j$ be projection onto $W_j$. Write $v_j=nh^{n-1}z_j+w_j$ in these coordinates. There is a polynomial $B_j$ in earlier root components such that $v_j=nh^{n-1}u_j+B_j(u_{<j})$. Define recursively $T_j=z_j-L_jB_j(T_{<j})$. This is a triangular polynomial automorphism of the $z$-coordinates. The image is exactly the graph
\[
 w_j=Q_jB_j(T_{<j}),\qquad 1\leq j\leq N.
\]
These equations hold over every $K$-algebra, so the assertion is scheme-theoretic. Subtracting the right sides from the $w$-coordinates gives a polynomial automorphism of $V_N$ taking the graph to a coordinate subspace. Its coordinate equations are a regular sequence. Summing the dimensions of the $W_j$ and applying the binomial summation identity gives the formula.
\end{proof}

\begin{corollary}
For $q\geq2$, the codimension satisfies $C_N\sim aN^{q-1}/(q-1)!$ as $N\to\infty$. In particular, over an infinite field the root jets form a proper Zariski closed subset of the jets with fixed initial form, for every $N\geq1$.
\end{corollary}
\begin{proof}
Expand $r(nm+j)-r(m+j)$ as a polynomial in $j$ of degree $q-2$ with leading coefficient $a/(q-2)!$ and sum. Positivity of every $c_j$ proves properness.
\end{proof}

The choice of complements is auxiliary; the vanishing conditions themselves are intrinsic. This distinction is important when using the equations in symbolic computation. The graph construction is stronger than a dimension count: it gives a polynomial retraction onto the root jet image by retaining the $z$-coordinates and replacing the $w$-coordinates by their prescribed values.

\section{Delayed obstructions and effective certificates}
\begin{theorem}
For $q\geq2$, any fixed nonzero $h\in S_m$, and every $N\geq1$, there exists a polynomial $f$ with initial form $h^n$ which agrees with $h^n$ through degree $nm+N$ but has no $n$th root in $R$.
\end{theorem}
\begin{proof}
Choose $b\in S_{nm+N+1}$ outside $(h^{n-1})$, possible by the dimension formula, and put $f=h^n+b$. The first $N$ lifts are zero by uniqueness. The next obstruction is the nonzero class of $b$. The scalar ambiguity of the initial root does not change the conclusion.
\end{proof}

This shows that a universal finite test depending only on the number of variables, the exponent and the initial degree cannot exist for arbitrary formal input. Nevertheless, every negative instance with an initial root has a finite certificate. Fix a monomial order and divide $b_j$ by $h^{n-1}$ in $S$. A nonzero remainder is a certificate of nonmembership in the principal ideal (see \cite{cox2015}), since a singleton consisting of a nonzero polynomial is a Gr\"obner basis of its principal ideal. This gives an exact algorithm for any specified truncation, and a semidecision procedure for nonexistence when coefficients are effectively available.

\begin{proposition}
Let $f\in S$ be nonzero and factor it in $S$ as $f=c\prod_i p_i^{e_i}$ with distinct irreducibles $p_i$. Put $I=\{i:p_i(0)=0\}$. Then $f$ has an $n$th root in $R$ if and only if $n\mid e_i$ for every $i\in I$ and the scalar $c\prod_{i\notin I}p_i(0)^{e_i}$ has an $n$th root in $K$.
\end{proposition}
\begin{proof}
The local ring $A=S_{(x_1,\ldots,x_q)}$ is excellent and regular, with completion $R$. Each $p_i$ for $i\in I$ defines a reduced quotient $A/(p_i)$, whose completion is reduced by excellence (see \cite{matsumura1986,stacks}). Thus $p_i$ is squarefree in the factorial ring $R$. Distinct such $p_i,p_k$ have no common prime factor in $R$: the ideal they generate has height two in $A$, and the two elements form a regular sequence, preserved by flat completion. Hence the valuations of $f$ at formal prime factors of $p_i$ are exactly $e_i$. This proves the divisibility requirement. After removing the resulting $n$th power of $\prod_{i\in I}p_i^{e_i/n}$, the remaining factor is a unit. Its root exists exactly when its constant term has a root in $K$, by the formal binomial expansion (see also \cite{sambale2023}). Necessity follows from the same valuation argument and comparison of constant terms in the remaining unit.
\end{proof}

This criterion is finite for polynomial input over fields with effective factorization and scalar root tests, for example $\mathbb Q$. It does not contradict the delayed obstruction theorem, because it uses the entire polynomial rather than a prescribed initial truncation.

\section{Application: quadratic spectral splitting}
Let $M\in\Mat_2(R)$, and write $T=\tr M$, $D=\det M$, $\Delta=T^2-4D$. The characteristic polynomial splits over $R$ if and only if $\Delta$ is a square, because $2$ is invertible. This criterion concerns eigenvalues, not diagonalizability.

\begin{theorem}
Suppose $\Delta=h^2+\sum_{j\geq1}\Delta_{2m+j}$ with $0\neq h\in S_m$. Formal eigenvalues exist in $R$ if and only if all the obstruction classes of Theorem~\ref{thm:lifting}, with $n=2$, vanish. At each step the obstruction lies in $(S/(h))_{2m+j}$. For two parameters, exactly $m$ obstruction coordinates occur at every step in the ambient discriminant jet space.
\end{theorem}
\begin{proof}
Apply Theorem~\ref{thm:lifting} and its dimension formula to $\Delta$. The eigenvalues, when they exist, are $(T\pm g)/2$ with $g^2=\Delta$.
\end{proof}

\begin{example}
Over $K[[x,y]]$ take $M=\left(\begin{smallmatrix}x&y^r\\y^s&-x\end{smallmatrix}\right)$ with $r,s\geq1$ and $r+s>2$. Its eigenvalues would be $\pm\sqrt{x^2+y^{r+s}}$. The initial root is $x$, but the first nonzero residual is $y^{r+s}$, which is not divisible by $x$. Thus no formal eigenvalues exist, although every sufficiently low jet agrees with a split spectral family when $r+s$ is large. For $r=s$ this example is symmetric, even over the real field.
\end{example}

\begin{example}
A nonlinear higher-order obstruction arises from $f=x^2+2xy^2+y^4+xy^3+y^5$. The first lift is $u_1=y^2$. At the next degree the residual is $xy^3$, so $u_2=y^3/2$. At degree five the residual is $y^5-2u_1u_2=0$. At degree six, however, the residual is $-y^6/4$, not divisible by $x$. Hence $f$ is not a square despite passing the first three lifting steps.
\end{example}

\subsection{Spectral projectors and formal diagonalization}
The distinction between splitting and diagonalization can be expressed by a second divisibility condition. In contrast to the graded obstructions for the discriminant, this condition is an ideal-membership test on the entries of the matrix.

\begin{theorem}
Let $M\in\Mat_2(R)$ and suppose that its discriminant is a nonzero square $g^2$ in $R$. Then $M$ is diagonalizable over $R$ if and only if
\[
 2M-(\tr M)I_2\in g\Mat_2(R).
\]
In particular, if $g$ is a nonunit, the existence of formal eigenvalues does not suffice for formal diagonalization.
\end{theorem}
\begin{proof}
Put $A=2M-(\tr M)I_2$. By Cayley--Hamilton, $A^2=g^2I_2$. If $M$ is diagonalizable, then $A$ is conjugate over $R$ to $\diag(g,-g)$, so every entry is divisible by $g$. Conversely, if $A=gC$ with $C\in\Mat_2(R)$, cancellation gives $C^2=I_2$. The matrices $E_\pm=(I_2\pm C)/2$ are complementary idempotents. Their images are finitely generated projective modules over the local ring $R$, hence free. After extension to the fraction field each has rank one, since $\tr C=0$ and $C^2=I_2$. Choosing a basis of each image gives an $R$-basis of $R^2$ in which $M$ is diagonal with entries $(\tr M\pm g)/2$.
\end{proof}

\begin{example}
The matrix $\left(\begin{smallmatrix}x&y\\0&-x\end{smallmatrix}\right)$ over $K[[x,y]]$ has eigenvalues $x,-x$ but is not diagonalizable: its off-diagonal entry is not divisible by $x$. Thus even a vanishing sequence of discriminant obstructions does not imply diagonalizability.
\end{example}

\section{Application: determinants of homogeneous matrix pencils}
The determinant is a natural source of formal series with prescribed initial powers. The following criterion is especially transparent for homogeneous perturbations of a scalar matrix.

\begin{theorem}
Let $h\in S_m$ be nonzero and $B\in\Mat_n(S_{m+d})$ with $d\geq1$. Write
\[
 \det(hI_n+tB)=\sum_{i=0}^n h^{n-i}e_i(B)t^i,
\]
where $e_0=1$ and $e_i$ are the elementary characteristic coefficients. Then $\det(hI_n+B)$ has an $n$th root in $R$ if and only if the formal series
\[
 H(t)=\left(1+\sum_{i=1}^n e_i(B)h^{-i}t^i\right)^{1/n}
\]
in $\Frac(S)[[t]]$ satisfies $h[t^j]H(t)\in S$ for every $j\geq1$. Moreover, if $h$ is squarefree, this is equivalent to $H(t)\in S[h^{-1}][[t]]$ having coefficients with pole order at most one along each irreducible factor of $h$.
\end{theorem}
\begin{proof}
The coefficient $h[t^j]H(t)$ is a homogeneous rational function of degree $m+jd$. If all are polynomials their sum converges formally and its $n$th power is the desired determinant. Conversely, the determinant has nonzero homogeneous blocks only in degrees $nm+jd$. Induction in Theorem~\ref{thm:lifting} forces all root blocks outside degrees $m+jd$ to vanish. In the remaining degrees the binomial coefficients over the fraction field solve the same unique recursion. The final assertion follows from unique factorization: the only possible denominators are powers of factors of $h$, and multiplication by a squarefree $h$ cancels exactly simple poles.
\end{proof}

The first two nontrivial necessary conditions are
\begin{gather*}
 h\mid e_2(B)-\frac{n-1}{2n}e_1(B)^2,\\
 h^2\mid \frac{e_3(B)}{n}-\frac{n-1}{n^2}e_1(B)e_2(B)+\frac{(n-1)(2n-1)}{6n^3}e_1(B)^3,
\end{gather*}
where $e_i=0$ for $i>n$. These follow by expanding the binomial series through degree three in $t$; the first root correction is $e_1(B)/n$. In particular, for trace-free $B$, $h\mid\tr(B^2)$ is necessary, by Newton's identities.

\begin{example}
Take $h=x$, $B=\diag(y^2,-y^2,0,\ldots,0)$. The determinant is $x^n-x^{n-2}y^4$. Its first nonzero correction to the initial power is not divisible by $x^{n-1}$. Thus the determinant is not an $n$th power, for every $n\geq2$.
\end{example}

\section{Application: cyclic covers and branch multiplicities}
Let $f\neq0$ in $R$, and consider the finite algebra $A_f=R[z]/(z^n-f)$. Assume in this section that $K$ is algebraically closed. Since $R$ is a regular local ring and hence factorial (see \cite{matsumura1986,eisenbud1995}), write $f=u\prod_{i=1}^s p_i^{e_i}$ with $u$ a unit and $p_i$ pairwise nonassociated prime elements. Every unit has an $n$th root. Put $d=\gcd(n,e_1,\ldots,e_s)$, with $d=n$ if $s=0$.

\begin{proposition}
The polynomial $z^n-f$ has exactly $d$ irreducible factors over the fraction field of $R$, each of degree $n/d$. The same factorization holds in $R[z]$. In particular, the cover splits into $n$ linear factors exactly when the graded obstruction procedure succeeds for exponent $n$ (including the initial-form test), with the unit case handled by the binomial expansion.
\end{proposition}
\begin{proof}
Write $f=b^d$ in $R$ using the unit root and the prime factorization. Then $z^n-f=\prod_{\zeta^d=1}(z^{n/d}-\zeta b)$. For each prime $\ell$ dividing $n/d$, at least one valuation of $b$ is not divisible by $\ell$, by the definition of $d$. Thus $\zeta b$ is not an $\ell$th power in the fraction field. The binomial irreducibility criterion (see \cite{lang2002}) applies since all roots of unity are present; the exceptional fourth-power condition is subsumed by the square condition. Each factor is therefore irreducible over the fraction field and, being monic, over $R$. The final assertion follows from Theorem~\ref{thm:lifting} and the unit case.
\end{proof}

The result describes generic components of the cover; it does not assert that the corresponding closed components are disjoint at the origin. For example, $z^2-x^2$ has two components meeting along $x=z=0$. The obstruction algorithm detects failure of complete splitting without first factoring the branch divisor in the completed ring.

\section{Conclusion and further questions}
The principal contribution of this work is the passage from coefficient equations to a uniform graded cokernel and a scheme-theoretic description of the fixed-initial-form jet image. The determinant and spectral criteria illustrate how this description can be used in concrete formal algebra problems. The factorization statements for polynomial input and cyclic covers are included as consequences of classical local algebra and binomial irreducibility, rather than as independent claims of novelty.

The preceding results describe the power map on the stratum with a fixed initial root. A natural next problem is to allow the initial form to vary and determine the singularities of the closure of the resulting jet image, including the strata where the order increases. Another problem is to replace the scalar power map by a polynomial map between modules. The derivative then need not be injective, and its syzygies may create genuine choices and higher compatibility conditions. In the matrix setting, one may ask for finite criteria in terms of characteristic coefficients and the factorization of the leading scalar polynomial, or for analogous criteria for non-scalar leading matrices. These are questions rather than claims of established results.

\end{document}